\documentclass[11pt,a4paper]{article}
\usepackage[margin=28mm]{geometry}
\usepackage{amsmath,amssymb,amsthm,mathtools}
\usepackage[hidelinks]{hyperref}
\usepackage{microtype}
\newtheorem{theorem}{Theorem}
\newtheorem{lemma}[theorem]{Lemma}
\newtheorem{corollary}[theorem]{Corollary}

\newtheorem{question}{Question}
\newtheorem{conjecture}{Conjecture}

\title{Improved Bounds for Spanning Tree Embeddings and Tree–Wheel Ramsey Numbers}
\author{Sayan Gupta}
\date{}
\begin{document}
\maketitle
\begin{abstract}
For a general graph $H$, the $H$-goodness of a tree $T_n$ with unbounded maximum degree does not always hold. In 2004, Chen et al. conjectured that $T_n$ is $W_{2m}$-good if $n\geq 2m+1$ and $\Delta(T_n)$ is not very large. Hafidh and Baskoro refined this conjecture by providing an explicit bound $\Delta(T_n)\leq n-2m+2$. Recently, Zhang et al. proved this conjecture for 
\begin{equation*}
    n\geq \max\left\{200^{81}m,\,
    12m^3-50m^2+64m-23\right\}
\end{equation*} 
In this article, we improve the cubic term to
$12m^2-34m+20$. We also refine the linear term by
reducing its coefficient to $200^{62}$ for all $m\geq61$. Our main ingredient is a spanning-tree embedding theorem
that improves the earlier results of Erd\H{o}s et al. and
Huang et al. by reducing the sufficient order from cubic
to quadratic. The proof uses a closure of a prescribed independent set to control the number of constraints in a greedy embedding. As a further consequence, we establish $R(T_n,K_{1,m})=n$ under the same quadratic order condition.

%Zhang, Chen and Zhang recently proved that every tree $T$ of order $n$ with maximum degree at most $n-2m+2$ satisfies $R(T,W_{2m})=2n-1$ whenever $n$ exceeds an explicit cubic function of $m$, where $W_{2m}=K_1\vee C_{2m}$. We reduce the sufficient order to $\max\{B(m),12m^2-34m+20\}$. Here $B(m)=\lceil(32m\,200^{60})^{m/(m-1)}\rceil$, which is at most $200^{81}m$ for $m\ge4$ and at most $200^{62}m$ for $m\ge61$. Our main ingredient is a spanning embedding theorem: every graph of order $n\ge 12m^2-34m+20$ and minimum degree at least $n-m$ contains every tree of order $n$ and maximum degree at most $n-2m+2$. The proof uses a closure of a prescribed independent set to control the number of constraints in a greedy embedding. As a further consequence, the same quadratic threshold suffices for $R(T,K_{1,m})=n$.
\end{abstract}


\section{Introduction}
All graphs considered in this article are finite and simple. We write $W_{m}$ for the wheel formed by adjoining a universal vertex to a cycle $C_{m}$. A tree of order $n$ is denoted by $T_n$. For two graphs $F$ and $H$, the Ramsey number $R(F,H)$ is the least integer $N$ such that every graph on $N$ vertices contains $F$ or its complement contains $H$ as a subgraph. A connected graph $F$ is called $H$-good if equality holds in Burr's lower bound \cite{burr}, namely
\[
 R(F,H)\ge (|V(F)|-1)(\chi(H)-1)+\sigma(H),
\]
where $\sigma(H)$ is the minimum size of a colour class in a proper $\chi(H)$-colouring of $H$ (provided $|V(F)|\ge\sigma(H)$). In Ramsey theory, it is an interesting question to ask whether two given graphs are Ramsey good under certain conditions.
\vspace{0.2cm}

The study of Ramsey goodness of trees has attracted considerable 
attention. Chv\'atal \cite{chvatal} proved that every tree $T_n$ 
is $K_m$-good. For a general graph $H$, sufficient order bounds for
the $H$-goodness of trees with bounded maximum degree $\Delta$
were obtained by Balla et al. \cite{balla} and subsequently
improved to a linear bound by Montgomery et al. \cite{mont}. However, the situation is  different for trees of unbounded maximum degree, as illustrated  by wheel graphs. For $m\geq3$ and $n\geq m+1$, the star $K_{1,n-1}$ is $W_{2m+1}$-good \cite{Hasmawati}. In contrast, it need not
be $W_{2m}$-good \cite{LiSchiermeyer}. This naturally leads to the following question:

\begin{question}
   What is the largest upper bound on $\Delta(T_n)$ that guarantees the $W_{2m}$-goodness of $T_n$?
\end{question}

\noindent In this regard, Chen et al. \cite{stars} conjectured that $\Delta(T_n)$ cannot be very large. Hafidh and Baskoro \cite{hafidh} refined this conjecture in the following way:

\begin{conjecture}
    Let $T_n$ be a tree with $\Delta(T_n)\leq n-2m+2$, where $m\geq2$ and $n\geq2m+1$. Then $T_n$ is $W_{2m}$-good.
\end{conjecture}

\noindent In a recent article, Zhang et al. \cite{zhang} proved this conjecture for sufficiently large \(n\), with a cubic sufficient order bound. In particular, they proved the following:

\begin{theorem}[Theorem~1, \cite{zhang}]\label{zhang tree-wheel}
Let $m\geq 2$ and $T_n$ be a tree of order $n$ with
\begin{equation*}
    n\geq \max\left\{200^{81}m,\,
    12m^3-50m^2+64m-23\right\}
\end{equation*}
and maximum degree $\Delta(T_n)\leq n-2m+2$. Then $R(T_n,W_{2m})=2n-1.$
\end{theorem}

In this paper, we improve the sufficient order bound of $n$ in 
Theorem~\ref{zhang tree-wheel} from cubic to quadratic, while 
retaining the same maximum-degree condition. We also refine 
the linear term by reducing its coefficient from $200^{81}$ 
to $200^{62}$ for all $m\geq 61$. Here we define
\begin{equation*}
    B(m)=\left\lceil(32m\,200^{60})^{m/(m-1)}\right\rceil.
\end{equation*}
\noindent A detailed analysis of $B(m)$ is given in the last section of this article. Our main result is as follows.

\begin{theorem}\label{main}
Let $m\ge4$ and let $T_n$ be a tree with $\Delta(T_n)\le n-2m+2$. If
\[
 n\ge\max\{B(m),12m^2-34m+20\},
\]
then $R(T_n,W_{2m})=2n-1$.
\end{theorem}
\noindent The principal tool of our proof is the following improvement of a spanning-tree theorem of Erd\H{o}s et al. \cite{efrs}, whose sufficient order is $n\geq 12m^3-50m^2+64m-23$. Huang et al. \cite{huang} recently obtained a cubic sufficient order $6m^3$ in a more general sparse connected graph setting. We have improved the order to a quadratic term. Our result is as follows.
\begin{theorem}\label{embed}
Let $m\ge3$ and $n\ge12m^2-34m+20$. Every graph $G$ of order $n$ with $\delta(G)\ge n-m$ contains every tree $T_n$ with $\Delta(T_n)\le n-2m+2$.
\end{theorem}

\noindent As a consequence of the above result, we have the following corollary. Indeed, a graph of order $n$ whose complement has no $K_{1,m}$ has minimum degree at least $n-m$, so Theorem~\ref{embed} gives the upper bound. The lower bound follows from considering the graph $K_{n-1}$. It does not contain $T_n$ and its complement is null graph, hence $K_{1,m}$-free. 

\begin{corollary}\label{star}
Under the hypotheses on $m,n$ and $T_n$ in Theorem~\ref{embed}, $R(T_n,K_{1,m})=n$.
\end{corollary}

\noindent The remainder of the paper is organized as follows. Section~2 collects notation and preliminary results. Section~3 proves the spanning-tree embedding theorem, and Section~4 establishes the tree--wheel Ramsey theorem. Section~5 contains concluding remarks.

\section{Preliminaries}
For a vertex $v$ in a graph $G$, write $N_G(v)$ and $N_G[v]$ for its open and closed neighbourhoods. If $A$ is a subset of $V(G)$, then the subgraph induced by $A$ is denoted as $G[A]$. For two disjoint subsets $X$ and $Y$ of $V(G)$, the induced bipartite subgraph is denoted by $G[X,Y]$. A leaf is a vertex of degree one and an end-edge is an edge incident with a leaf. A suspended path is a path all of whose internal vertices have degree two in the ambient graph. A graph $G$ is said to be Hamilton-connected if every pair of distinct vertices of $G$ is joined by a Hamiltonian path, that is, a path containing every vertex of $G$. We use the elementary fact that a graph of minimum degree at least $r-1$ contains every tree of order $r$. Indeed, choose an arbitrary vertex of the tree as its root
and embed the vertices in an order such that every vertex
other than the root is embedded after its parent.
The minimum degree condition ensures that an unused
neighbour of the image of its parent is always available. We also use Hall's marriage theorem in the proof of Theorem~\ref{embed}. This result can be found in any standard graph theory book. Apart from that we use the following result on Hamilton-connectedness due to Ore. 

\begin{lemma}[Ore \cite{ore}]\label{hamilton-connected}
Every graph $G$ of order $n\geq3$ with
$\delta(G)\geq (n+1)/2$ is Hamilton-connected.
\end{lemma}

\noindent We also require the following tree embedding result
due to Havet et al., which plays an important role
in the proof of Theorem~\ref{main}.

\begin{lemma}[Havet et al. \cite{havet}]\label{havet}
Put $\gamma=200^{-30}$. A graph with maximum degree at least $n-1$ and minimum degree at least $(1-\gamma)n$ contains every tree of order $n$.
\end{lemma}

\noindent The following two lemmas provide sufficient conditions
for the existence of even cycles of prescribed lengths
and will be used in the proof of Theorem~\ref{main}.

\begin{lemma}[Verstra\"ete \cite{ver}]\label{ver}
A graph of order $p$ with at least $8(m-1)p^{1+1/m}$ edges contains a cycle of length $2m$, for $m\ge2$.
\end{lemma}
\begin{lemma}[Jackson \cite{jackson}]\label{jack}
Let $J$ be bipartite with parts $X,Y$, where $|X|\ge2$, and every vertex in $X$ has degree at least $t$, with $2\le t\le |Y|\le2t-2$. Then $J$ contains $C_{2r}$ for each $2\le r\le\min\{|X|,t\}$.
\end{lemma}

\noindent To establish Theorem~\ref{embed}, we use the following
structural result of Zhang and Chen (Lemma~4 in \cite{zc_trich}), which allows us to divide the embedding problem into three cases.

\begin{lemma}[Zhang and Chen {\cite{zc_trich}}]\label{zc_sparse}
Let $G$ be a connected graph of order $n$ with $n+k-2$ edges, where $k\ge1$, $n\ge q\ge3$. Suppose $G$ has neither a suspended path on $q$ vertices nor a matching of $\ell\geq 3$ end-edges. Put
\[
 \alpha=(q-2)(2\ell+3k-8)+1.
\]
Then at most $\alpha$ vertices of $G$ have degree at least two, and some vertex is adjacent to at least $\left\lceil (n-\alpha)/(\ell-1)\right\rceil$ leaves.
\end{lemma}

\section{Spanning Tree Embeddings}
In this section, we establish our spanning-tree embedding
theorem. This is the key tool for our result. We begin with a closure lemma for forests, which allows us to enlarge a prescribed vertex set in a controlled manner so that every vertex outside the resulting set has
at most one neighbour in it.

\begin{lemma}\label{closure}
Let $F$ be a forest and $\emptyset\ne S_0\subseteq V(F)$. There exists a sequence (can be empty as well) of distinct vertices $z_1,\ldots,z_t$ outside $S_0$, where $0\le t\le |S_0|-1$. Put $S_i=S_0\cup\{z_1,\ldots,z_i\}$. Then
\begin{enumerate}
\item $2\le |N_F(z_i)\cap S_{i-1}|\le |S_0|-i+1$ for $1\le i\le t$;
\item $|N_F(v)\cap S_t|\le1$ for every $v\in V(F)\setminus S_t$.
\end{enumerate}
\end{lemma}
\begin{proof}
Starting with $S_0$, repeatedly add a vertex outside the current
set having at least two neighbours in it, until no such vertex
exists. Let $z_1,\ldots,z_t$ be the vertices added in this process. Since $F$ is a forest, the neighbours of $z_i$ in $S_{i-1}$
belong to pairwise distinct components of $F[S_{i-1}]$.
Otherwise, a path joining two such neighbours in $F[S_{i-1}]$,
together with $z_i$, would form a cycle in $F$.
Thus, adding $z_i$ merges at least two components of
$F[S_{i-1}]$ into one. Since at least one component always remains,
we have $t\leq |S_0|-1$.

Since \(i-1\) vertices have already been added, the number of components of \(F[S_{i-1}]\) is at most \(|S_0|-(i-1)\). Moreover, as the number of components never
increases during the process, we have
\[
    2\leq |N_F(z_i)\cap S_{i-1}|\leq |S_0|-i+1
\]
for each $i\in\{1,\ldots,t\}$. Finally, by the termination
criterion, every vertex outside $S_t$ has at most one
neighbour in $S_t$.
\end{proof}

\begin{lemma}\label{leaf}
Let $m\ge3$, $n\ge m^2+1$. Let $G $ and $T$ be graphs of order $n$, where $\delta(G)\ge n-m$ and $T$ is a tree with $\Delta(T)\le n-2m+2$. If some vertex of $T$ is adjacent to at least $2m-2$ leaves, then $T\subseteq G$.
\end{lemma}
\begin{proof}
Choose a vertex $v$ of $T$ adjacent to a set $L$ of exactly $2m-2$ leaves. Fix $u\in V(G)$ and put $B=V(G)\setminus N_G[u]$. Then $|B|\le m-1$ as $\delta(G)\ge n-m$. Since $\Delta(T)\le n-2m+2$, the forest induced by $V(T)\setminus N_T[v]$ has at least $2m-3$ vertices. Hence it contains an independent set of size at least $m-1$. Choose an independent subset $I$ of size $|B|$ therein.
Since $S_0=I\cup\{v\}$ is independent, we can embed
$S_0$ by mapping $v$ to $u$ and $I$ bijectively to $B$. This is an embedding of $S_0=I\cup\{v\}$, since $S_0$ is independent.
\vspace{0.1cm}

Note that $T-L$ is a forest and $S_0\subseteq V(T- L)$. Apply Lemma~\ref{closure} in $T-L$ with initial set being $S_0$ to obtain $S=S_t$. Write $s=|S_0|= |B|+1\leq m$. We extend the embedding to $S$ by embedding the vertices
$z_1,\ldots,z_t$ one by one.
Suppose we have already embedded
\[
S_{i-1}=S_0\cup\{z_1,\ldots,z_{i-1}\}
\]
and now want to embed $z_i$. Since $|S_{i-1}|=s+i-1,$ the number of unused vertices in $G$ is exactly $n-|S_{i-1}|=n-s-i+1.$ 
By Lemma~\ref{closure}, $z_i$ has at most $s-i+1$ neighbours
in $S_{i-1}$. Since $\delta(G)\geq n-m$, the image of each
such neighbour is non-adjacent to at most $m-1$ unused
vertices. Thus, at most $(s-i+1)(m-1)$ unused vertices
are forbidden as images of $z_i$. Hence, the number of
available images for $z_i$ is at least
\begin{align*}
    n-s-i+1-(s-i+1)(m-1)=n-ms+(i-1)(m-2)\geq n-m^2\geq 1,
\end{align*}
where the inequalities follow from $s\leq m$, $m\geq 3$
and $n\geq m^2+1$. Therefore, a suitable image for $z_i$
always exists. Note that at each step, we only need to preserve the
adjacencies of $z_i$ to its already embedded neighbours.
The remaining adjacencies are preserved when the
corresponding neighbours are subsequently embedded.
Thus, the embedding extends to $S$. 

We now extend the embedding from $S$ to $T-L$.
Choose an arbitrary vertex as the root of each component
of $T-(S\cup L)$ and embed its vertices in increasing
order of distance from the root. Thus, each vertex has
at most one previously embedded neighbour within its
component, namely its parent if it is not a root.
Moreover, by Lemma~\ref{closure}, it has at most one
neighbour in $S$. Since $\delta(G)\geq n-m$, at most
$2(m-1)$ unused vertices are forbidden as its image.
As the vertex under consideration and the $2m-2$ reserved
leaves in $L$ remain unembedded, at least $2m-1$ vertices
of $G$ remain unused. Hence, an available image always
exists, and the embedding extends to all of $T-L$.
Finally, since $u$ and every vertex of
$B=V(G)\setminus N_G[u]$ have already been used,
all remaining unused vertices are adjacent to $u$.
As every leaf in $L$ is adjacent to $v$, whose image
is $u$, any bijection between $L$ and the remaining
unused vertices completes the embedding of $T$ into $G$.
\end{proof}

\noindent The following tree trichotomy follows directly from Lemma~\ref{zc_sparse}.
\begin{corollary}\label{trichotomy}
Let $m\ge3$ and let $T$ be a tree of order $n\ge12m^2-34m+20$. Then at least one of the following holds:
\begin{enumerate}
\item $T$ has a suspended path on $2m+1$ vertices;
\item $T$ has a matching of $2m-2$ end-edges;
\item some vertex of $T$ is adjacent to at least $2m-2$ leaves.
\end{enumerate}
\end{corollary}
\begin{proof}
Suppose (1) and (2) fail. Apply Lemma~\ref{zc_sparse} with $k=1$, $q=2m+1$ and $\ell=2m-2$. It gives a vertex adjacent to at least
\[
 \left\lceil\frac{n-\alpha}{2m-3}\right\rceil
 \quad\text{leaves},\qquad
\text{ where } \alpha=(2m-1)(4m-9)+1.
\]
Since $n\ge\alpha+(2m-3)^2+1=12m^2-34m+20$, this number is at least $2m-2$.
\end{proof}

\begin{proof}[Proof of Theorem~\ref{embed}]
Let $G$ be a graph of order $n\ge12m^2-34m+20$ with $\delta(G)\geq n-m$ and $T$ be a tree of order $n$ with $\Delta(T)\leq n-2m+2$, where $m\geq 3$. We apply Corollary~\ref{trichotomy} to $T$. Suppose $T$ contains a suspended path on $2m+1$ vertices. Since its internal vertices have degree two in $T$, deleting them and joining the endpoints by an edge yields a tree $T'$ of order $n-2m+1$. As $\delta(G)\geq n-m\geq |V(T')|-1$, we can embed $T'$ greedily by embedding each vertex after
its parent. Let $x,y$ be the images of the endpoints of the suspended
path and $U$ be the set of unused vertices of $G$ in the process of $T'$ embedding. This implies $|U|=2m-1$ and hence the graph $G[U\cup\{x,y\}]$ has order $2m+1$. Moreover, each vertex of this induced subgraph
has at most $n-2m-1$ neighbours outside it. Hence,
\begin{align*}
    \delta(G[U\cup\{x,y\}])
    &\geq \delta(G)-(n-2m-1)\\
    &\geq m+1>\frac{ 2m+1}{2}.
\end{align*}
Thus, $G[U\cup\{x,y\}]$ is Hamilton-connected due to Lemma~\ref{hamilton-connected} and contains
a Hamiltonian path with endpoints $x$ and $y$.
Since the internal vertices of the original suspended path
have no neighbours outside the path, embedding them along
this Hamiltonian path completes the embedding of $T$ into $G$.

If $T$ contains a matching of $2m-2$ end-edges, delete the leaf endpoints, which yields another tree $T'$ of order $n-2m+2$. Using a similar argument from the previous case, we can greedily embed $T'$ in $G$. Let $X$ be the set of images of the distinct parents of
the deleted leaves and $Y$ be the set of unused vertices of $G$ after the embedding of $T'$. Let $H$ be the bipartite subgraph $G[X,Y]$ of $G$. Clearly, $|X|=|Y|=2m-2$. Since each vertex of $G$ has at most $m-1$
non-neighbours other than itself, we have $\delta(H)\geq m-1$. For any nonempty subset $A\subseteq X$, if $|A|\leq m-1$, then $|N_H(A)|\geq m-1\geq |A|$. If $|A|\geq m$, then every vertex of $Y$ has a neighbour in $A$; otherwise, its degree in $H$ would be at most $|X\setminus A|\leq m-2$, a contradiction. Thus, $N_H(A)=Y$ and $|N_H(A)|\geq |A|$. Hence, by Hall's marriage theorem, $H$ contains a perfect
matching. Mapping each deleted leaf to the vertex matched
to the image of its parent completes the embedding of $T$.

In the remaining case, we apply Lemma~\ref{leaf}. Since $12m^2-34m+20\ge m^2+1$ for $m\ge3$, we conclude that $T\subseteq G$. This proves the theorem.
\end{proof}

\section{Proof of The Tree-Wheel Ramsey Theorem}
Our proof builds on the two-dense-subgraph method developed by Zhang et al. \cite{zhang}. We present the reduction explicitly to illustrate how their structural approach, combined with our spanning-tree embedding result, yields an improved quadratic order condition.
\begin{lemma}\label{dense}
Let $m\ge4$, $0<\alpha\le1/20$, $q=\lfloor\alpha n\rfloor$, and suppose $\alpha n\ge6$ and $n^{1-1/m}\ge32m\alpha^{-2}$. If $H$ has order $p$ with $2q\le p\le n+q-1$ and $\overline H$ contains no $C_{2m}$, then $H$ has an induced subgraph $D$ with $|D|\ge p-q+1$ and $\delta(D)\ge p-q$.
\end{lemma}
\begin{proof}
Successively delete vertices of current degree less than
$p-q$ until no such vertex remains. Suppose at least $q$
vertices are deleted, and let $v_1,\ldots,v_q$ be the first
$q$ deleted vertices. Put $H_0=H$ and
$H_i=H-\{v_1,\ldots,v_i\}$ for $1\leq i\leq q$.
Since $|V(H_{i-1})|=p-i+1$ and
$d_{H_{i-1}}(v_i)\leq p-q-1$, we have
\begin{align*}
    d_{\overline{H_{i-1}}}(v_i)\geq (p-i)-(p-q-1)=q-i+1.
\end{align*}
As no complementary edge is counted twice during this
deletion process, we obtain
\begin{equation*}
     e(\overline{H})
    \geq \sum_{i=1}^{q}(q-i+1)
    =\frac{q(q+1)}{2}\ge (\alpha n)^2/3.
\end{equation*}
The last inequality follows from $q\ge\alpha n-1$ and $\alpha n\ge6$. Since $\alpha^2 n^{1-1/m}\ge32m$, we obtain
\[
 e(\overline H)\ge \frac{32m}{3}n^{1+1/m}
 >8(m-1)(n+q-1)^{1+1/m}\geq 8(m-1)p^{1+\frac{1}{m}}.
\]
Lemma~\ref{ver} implies that $\overline{H}$ contains a $C_{2m}$, which is a contradiction. Thus the process stops before $q$ deletions, yielding $D$.
\end{proof}

\begin{lemma}\label{numeric}
For $m\geq4$, we have
$32m\cdot200^{60}\leq B(m)\leq200^{81}m$.
Moreover, $B(m)\leq200^{62}m$ for $m\geq61$.
If $n\geq B(m)$ and $200^{-30}\leq\alpha\leq1/20$, then
\[
    \alpha n\geq6,\qquad
    n^{1-1/m}\geq32m\alpha^{-2},\qquad
    m\leq q\leq n/20,
\]
where $q=\lfloor\alpha n\rfloor$.
\end{lemma}

\begin{proof}
The lower bound on $B(m)$ follows directly from its
definition. Since $\log(Cm)/m$ is decreasing for
$C\geq1$ and $m\geq4$, the function
$(Cm)^{1-1/m}/m$ is increasing. Thus,
\begin{align*}
    \frac{(200^{81}m)^{1-1/m}}{m}
    &\geq\frac{200^{60+3/4}}{4^{1/4}}
    >32\cdot200^{60}\quad (m\geq4),\\
    \frac{(200^{62}m)^{1-1/m}}{m}
    &\geq\frac{200^{62-62/61}}{61^{1/61}}
    >32\cdot200^{60}\quad (m\geq61).
\end{align*}
By the definition of $B(m)$, both upper bounds follow.
\vspace{0.2cm}

 Suppose $n\geq B(m)$. By definition of $B(m)$, we have
$n^{1-1/m}\geq32m\cdot200^{60}\geq32m\alpha^{-2}$.
Moreover, $\alpha n\geq32m\cdot200^{30}>\max\{6,m+1\}$.
Hence, $\alpha n\geq6$ and
\begin{equation*}
    m\leq q=\lfloor\alpha n\rfloor\leq\alpha n\leq n/20.
\end{equation*}
\end{proof}
\noindent With the numerical estimates established, we are now
ready to prove Theorem~\ref{main}. We divide the proof
into two cases according to the maximum degree of $G$.

\begin{proof}[Proof of Theorem~\ref{main}]
The disjoint union of two copies of $K_{n-1}$ establishes the lower bound. For the upper bound, suppose $G$ has order $2n-1$, contains no $T$ of order $n$ with $\Delta(T)\leq n-2m+2$, and $\overline G$ contains no $W_{2m}$. Use Lemma~\ref{numeric} to choose the parameters separately in the two cases.

\medskip\noindent\textit{Case 1: $\Delta(G)\ge n-1$.}
Put $\gamma=200^{-30}$ and $q=\lfloor\gamma n\rfloor$.
Since $\Delta(G)\geq n-1$ and $G$ is $T$-free,
Lemma~\ref{havet} implies that $\delta(G)<(1-\gamma)n$.
Choose a vertex $u$ of minimum degree in $G$. Then
\begin{equation*}
    d_{\overline G}(u)
    =2n-2-\delta(G)
    >n+\gamma n-2
    \geq n+q-2.
\end{equation*}
Thus, $d_{\overline G}(u)\geq n+q-1$.
Choose a subset $A\subseteq N_{\overline G}(u)$ of size
$n+q-1$ and put $H=G[A]$. Since $\overline G$ is
$W_{2m}$-free, $\overline H$ contains no $C_{2m}$;
otherwise, such a cycle together with $u$ forms a
$W_{2m}$ in $\overline G$. By Lemma~\ref{numeric}, the numerical hypotheses of Lemma~\ref{dense} are satisfied. Applying Lemma~\ref{dense}
with $\alpha=\gamma$ and $p=n+q-1$, we obtain an induced
subgraph $D$ of $H$ satisfying
\begin{equation*}
    |V(D)|\geq p-q+1=n
    \quad\text{and}\quad
    \delta(D)\geq p-q=n-1.
\end{equation*}
Hence, $T$ can be greedily embedded into $D$, and therefore
into $G$, a contradiction.

\medskip\noindent\textit{Case 2: $\Delta(G)\le n-2$.}
Put $\alpha=1/20$ and $q=\lfloor n/20\rfloor$.
Since $\Delta(G)\leq n-2$, we have $\delta(\overline G)\geq n$.
Choose a vertex $u\in V(G)$ and a subset
$A\subseteq N_{\overline G}(u)$ of size $n$.
By the $W_{2m}$-freeness of $\overline G$, the graph
$\overline G[A]$ contains no $C_{2m}$.
Applying Lemma~\ref{dense} to $G[A]$, we obtain an
induced subgraph $H_1$ satisfying
\[
    n-q+1\leq |V(H_1)|\leq n,\qquad
    \delta(H_1)\geq n-q.
\]
\noindent Thus, any vertex $v\in V(H_1)$ has at most $q-1$
neighbours in $\overline G$ within $H_1$ and hence
at least $n-q+1$ outside $H_1$.
Choose a set $B$ of $n-q+1$ such outside neighbours.
Since $\overline G[B]$ contains no $C_{2m}$, another
application of Lemma~\ref{dense} to $G[B]$ yields an
induced subgraph $H_2$, disjoint from $H_1$, satisfying
\[
    n-2q+2\leq |V(H_2)|\leq n-q+1,\qquad
    \delta(H_2)\geq n-2q+1.
\]

\noindent Since $\Delta(G)\leq n-2$ and $\delta(H_i)\geq n-2q+1$
for each $i\in\{1,2\}$, every vertex of $H_i$ has at least
$n-2q+1$ neighbours within $H_i$ and hence at most
$2q-3$ neighbours in $G$ outside $H_i$. Finally, let $Z=V(G)\setminus(V(H_1)\cup V(H_2))$.
Since $H_1$ and $H_2$ are vertex-disjoint, together
they contain at least $2n-3q+3$ vertices. As
$|V(G)|=2n-1$, we obtain $|Z|\leq 3q-4$. Here we make the following claim.
\vspace{0.2cm}

\noindent\textsl{Claim 1.} Every $z\in Z$ has at most $m-1$
neighbours in $\overline G$ in at least one of $H_1$ and $H_2$.

\begin{proof}
Suppose that $z$ has at least $m$ neighbours in $\overline G$
in each of $H_1$ and $H_2$. Since $\delta(\overline G)\geq n$
and $|Z|\leq 3q-4$, at least $n-3q+5$ neighbours of $z$
in $\overline G$ lie in $V(H_1)\cup V(H_2)$.
Hence, the larger of the two neighbourhoods has size at least
$(n-3q+5)/2\geq 6q$, as $n\geq 20q$. Choose $m$ vertices $X$ from the smaller neighbourhood and $6q$ vertices $Y$ from the larger one.
Since $X$ and $Y$ lie in distinct subgraphs, every vertex
of $X$ has at most $2q-3$ neighbours in $G$ within $Y$.
Thus, each vertex of $X$ has at least $6q-(2q-3)=4q+3$
neighbours in $\overline G$ within $Y$.
Since $q\geq m\geq4$, we have $2\leq t=4q+3\leq
|Y|=6q\leq 2t-2$. Moreover, $|X|=m\leq t$.
Thus, all the hypotheses of Lemma~\ref{jack} are
satisfied, yielding a $C_{2m}$ in $\overline G[X,Y]$. This cycle, together with $z$ as its hub, forms a $W_{2m}$ in
$\overline G$, a contradiction.
\end{proof}

By Claim~1, assign each $z\in Z$ to one of the subgraphs
in which it has at most $m-1$ neighbours in $\overline G$.
Since $|V(G)|=2n-1$, at least one of the resulting two
parts contains at least $n$ vertices. Choose an induced
subgraph $F$ of $G$ of order $n$ from this part containing the
entire subgraph $H_i$. Let $H_j$ be the other dense subgraph, where
$\{i,j\}=\{1,2\}$. Since $H_i$ and $H_j$ are
vertex-disjoint, every vertex of $H_i$ has at most
$2q-3$ neighbours in $G$ outside $H_i$, hence at most $2q-3$ neighbours in $G$ within $H_j$. Moreover, by Claim~1 and the assignment of vertices,
each $z\in V(F)\setminus V(H_i)$ has at most $m-1$
neighbours in $\overline G$ within $H_i$ and hence
at least $|V(H_i)|-(m-1)\geq n-2q-m+3$
neighbours in $G$ within $H_i$. Since $\Delta(G)\leq n-2$,
it has at most $2q+m-5$ neighbours outside $H_i$, and hence within $H_j$. Recall that every vertex of $H_i$ has at most
$2q-3$ neighbours in $G$ within $H_j$. Since $m\geq4$, combining these two bounds, we conclude that every vertex of $F$ has at most
$2q+m-5$ neighbours in $G$ within $H_j$.
\vspace{0.2cm}

\noindent\textsl{Claim 2.} $\delta(F)\geq n-m$.
 \begin{proof}
 If possible, let $\delta(F)\leq n-m-1$. Then $\Delta(\overline{F})\geq m$ as $|V(F)|=n$ and consequently we can choose a vertex $v$ with $X\subseteq N_{\overline{F}}(v)$ such that $|X|=m$. Since $|V(H_j)|\geq n-2q+2$ and $v$ has at most
$2q+m-5$ neighbours in $G$ within $H_j$, it has at least
$n-4q-m+7\geq6q$ neighbours in $\overline G$ within $H_j$,
as $n\geq20q$ and $m\leq q$. Choose a set $Y$ of $6q$
such neighbours. As $X\subseteq V(F)$, every vertex of $X$
has at least $6q-(2q+m-5)=4q-m+5$ neighbours in
$\overline G$ within $Y$. Taking $t=4q-m+5$, we have
$2\leq t\leq |Y|\leq2t-2$ and $|X|=m\leq t$.
Hence, Lemma~\ref{jack} yields a $C_{2m}$ in
$\overline G[X,Y]$, which together with $v$ forms
a forbidden $W_{2m}$ in $\overline G$, a contradiction.
\end{proof}

Since $|V(F)|=n$, $\delta(F)\geq n-m$,
$\Delta(T)\leq n-2m+2$ and $n\geq12m^2-34m+20$,
Theorem~\ref{embed} implies that $T\subseteq F\subseteq G$,
contradicting the $T$-freeness of $G$. This completes
the proof.
\end{proof}

\section{Concluding remarks}

Theorem~\ref{main} improves the sufficient order in
\cite{zhang} from cubic to quadratic. Moreover,
for $m\geq61$, our result holds whenever
\[
    n\geq\max\{200^{62}m,12m^2-34m+20\}.
\]
The main ingredient is the closure argument, which,
combined with the tree trichotomy of Zhang and Chen,
yields the quadratic spanning-tree embedding bound. Although the linear coefficient has been reduced, it remains large due to the use of Lemma~\ref{havet}. It would be interesting to determine whether a linear
sufficient order in $m$ can be established in
Theorem~\ref{main} or Theorem~\ref{embed}.
\vspace{0.2cm}

\noindent \textbf{Acknowledgment:} The author thanks NISER Bhubaneswar and Homi Bhabha National Institute Mumbai for funding his PhD fellowship.

\bigskip
\noindent
\textsc{Sayan Gupta}\\
School of Mathematical Sciences\\
National Institute of Science Education and Research (NISER) Bhubaneswar\\
Jatni, Khurda-752050, Odisha, India.\\[2mm]
Homi Bhabha National Institute (HBNI)\\
Training School Complex, Anushakti Nagar, Mumbai-400094, India.\\[2mm]
\textit{E-mail addresses:}
\texttt{sayan.gupta@niser.ac.in, sayangupta4u@gmail.com}
\end{document}